\pdfoutput=1
\documentclass[11pt,a4paper,reqno]{amsart}
\usepackage[T1]{fontenc}
\usepackage{lmodern,amsmath,amssymb}
\usepackage{microtype}
\usepackage{booktabs}
\usepackage{xcolor}
\usepackage[hmargin=29mm,vmargin=26.5mm]{geometry}
\usepackage{xurl}
\definecolor{linkblue}{HTML}{1A3C6E}
\usepackage[colorlinks=true,linkcolor=linkblue,citecolor=linkblue,urlcolor=linkblue,pdfencoding=auto]{hyperref}
\hypersetup{
  pdftitle={Lean Proofs of Two Generalizations of the Brocard--Ramanujan Conjecture},
  pdfauthor={Florent Tariolle},
  pdfsubject={Brocard--Ramanujan generalizations, factorial divisor quotients, Gauss factorials},
  pdfkeywords={Brocard--Ramanujan problem, Kihel--Luca equations, Gauss factorials, odd double factorials, Farey intervals, spectral height inequality, Lean 4, formal verification}}

\newtheorem{theorem}{Theorem}
\newtheorem{corollary}[theorem]{Corollary}
\newtheorem{proposition}[theorem]{Proposition}
\newtheorem{lemma}[theorem]{Lemma}
\theoremstyle{remark}

\newcommand{\code}[1]{\texttt{\detokenize{#1}}}
\newcommand{\fpath}[1]{\nolinkurl{#1}}
\newcommand{\ind}{\mathbf{1}}
\DeclareUnicodeCharacter{2115}{\ensuremath{\mathbb{N}}}
\DeclareUnicodeCharacter{2203}{\ensuremath{\exists}}
\DeclareUnicodeCharacter{2194}{\ensuremath{\leftrightarrow}}
\DeclareUnicodeCharacter{2228}{\ensuremath{\vee}}
\DeclareUnicodeCharacter{2227}{\ensuremath{\wedge}}
\DeclareUnicodeCharacter{2200}{\ensuremath{\forall}}
\DeclareUnicodeCharacter{2192}{\ensuremath{\rightarrow}}
\DeclareUnicodeCharacter{220F}{\ensuremath{\prod}}
\DeclareUnicodeCharacter{2208}{\ensuremath{\in}}
\DeclareUnicodeCharacter{2223}{\ensuremath{\mid}}
\DeclareUnicodeCharacter{00AC}{\ensuremath{\neg}}
\DeclareUnicodeCharacter{203C}{\ensuremath{!!}}
\newcommand{\Qbar}{\overline{\mathbb Q}}
\newcommand{\Qpbar}{\overline{\mathbb Q}_p}
\newcommand{\Cp}{\mathbb C_p}
\newcommand{\rad}{\operatorname{rad}}
\newcommand{\lcm}{\operatorname{lcm}}

\DeclareRobustCommand{\papertitle}{%
  \LARGE Lean Proofs of Two Generalizations of the\\[.34em] Brocard--Ramanujan Conjecture}
\DeclareRobustCommand{\paperbyline}{%
  \normalsize\scshape\href{https://orcid.org/0009-0007-4877-3845}{\color{black}Florent Tariolle}}
\title{\papertitle}
\author{\paperbyline}
\email{florent.tariolle@gmail.com}
\urladdr{https://tariolle.com/}

\begin{document}

\begin{abstract}
We give unconditional, machine-checked proofs in Lean~4 of two
classifications that generalize the Brocard--Ramanujan conjecture and
resolve equations~(9) and~(10) of Kihel and Luca~(2008) as well as the
odd double-factorial equation \((2m-1)!!+1=y^2\). First, setting
\(T(n)=\prod_{d\mid n}d\), we show that for all positive integers
\(n,Q\) with \(Q\mid T(n)\) and all \(y\in\mathbb N\), the equation
\(n!/Q+1=y^2\) holds if and only if \((n,Q,y)\) is one of nine explicit
triples. Second, for Gauss factorials
\(G(n,d)=\prod_{1\le k\le n,\,\gcd(k,d)=1}k\), we show that for all
positive integers \(n,d\) with \(d\mid n\) and all \(y\in\mathbb N\),
the equation \(G(n,d)+1=y^2\) holds if and only if \((n,d,y)\) is one of
seven explicit triples. Analytically, we combine weighted spectral height inequalities at
gaps~\(1\) and~\(2\) with self-contained Chebyshev and
least-common-multiple estimates to reduce both families to explicit
finite ranges. The remaining cases are discharged inside the Lean kernel
via exact Farey-interval certificates over squarefree divisor cores and
modular non-residue sieves. Both classifications depend solely on Lean's
three standard axioms, with no additional hypotheses.
\end{abstract}

\maketitle
\pagestyle{plain}

\section{Introduction}

The classical Brocard--Ramanujan problem asks for all integer solutions
of \(n!+1=m^2\)~\cite{brocard1876,brocard1885,ramanujan1913}; an
unconditional Lean~4 proof showing that \(n\in\{4,5,7\}\) are the only
solutions was recently given in~\cite{tariolle2026}. A natural question
is how far the spectral height method behind that resolution extends
once factors are removed from \(n!\).

In 2008, Kihel and Luca introduced two variants of Brocard's
equation~\cite[p.~362]{kihel-luca2008}, obtained by omitting either
the divisors of \(n\) or all integers sharing a nontrivial factor with
\(n\):
\[
  F(n) = \prod_{\substack{1\le k\le n\\ k\nmid n}} k,
  \qquad
  R(n) = \prod_{\substack{1\le k\le n\\ \gcd(k,n)=1}} k.
\]
For the nondivisor product \(F(n)\), Kihel and Luca proved that
\(F(n)+A=y^2\) has only finitely many solutions when \(A\) is \emph{not}
a square~\cite[Theorem~3]{kihel-luca2008}. Under a weak form of Hall's
conjecture, they obtained finiteness also for square
\(A\)~\cite[Theorem~5]{kihel-luca2008}. For \(A=1\), their
equation~(9), a search through \(n\le 10^5\) found only
\(n\in\{4,5\}\). Kihel, Luca and Togb\'e later recalled this computation
and studied the distribution of the distinct values of
\(|F(n)-y^2|\)~\cite[p.~3 and Theorem~4.1]{kihel-luca-togbe2010}. For
the reduced-residue product \(R(n)\), their equation~(10) asks for all
solutions of \(R(n)+1=y^2\); here \cite[Theorem~6]{kihel-luca2008}
establishes congruence restrictions on the prime factors of \(n\), and
the ensuing remark notes that the candidate indices have asymptotic
density zero. We use these congruence restrictions as a key ingredient
in the composite-radical branch below.

Each of \(F(n)\) and \(R(n)\) sits inside a broader two-parameter family
containing \(n!\) at the opposite extreme. Writing
\(T(n)=\prod_{d\mid n}d\), the partition \(n!=T(n)F(n)\) suggests
allowing division by an arbitrary positive divisor \(Q\mid T(n)\),
interpolating between \(n!\) (\(Q=1\)) and \(F(n)\) (\(Q=T(n)\)).
Likewise, for any positive divisor \(d\mid n\), the \emph{Gauss
factorial}~\cite{cosgrave-dilcher2011}
\[
  G(n,d) = \prod_{\substack{1\le k\le n\\ \gcd(k,d)=1}} k
\]
interpolates between \(n!=G(n,1)\) and \(R(n)=G(n,n)\), and at \(d=2\)
with \(n=2m\) even specializes to the \emph{odd double factorial}
\[
  G(2m,2) = (2m-1)!! = 1\cdot 3\cdot 5\cdots(2m-1).
\]
The double-factorial equation \(x!!+A=y^2\) was studied by
Ulas~\cite[Theorem~3.1 and Table~3]{ulas2012}, who established
finiteness conditionally under Hall's conjecture and recorded, for
\(A=1\) and \(x\le 50\), the four solutions \(x\in\{3,4,5,6\}\) (of
which \(3!!+1=2^2\) and \(5!!+1=4^2\) are the odd cases). The even case \(x=2m\) of \(x!!+1=y^2\) was recently resolved
unconditionally in Lean~4 by Gao~\cite{gao2026}, showing that only
\(x\in\{4,6\}\) occur; combined with
Corollary~\ref{cor:specializations}(4) below, this completes the
unconditional classification of \(x!!+1=y^2\) for all positive integers
\(x\).

Table~\ref{tab:small} displays the initial values of these products. At
\(n=6\), for example, \(6!=720\), \(T(6)=36\), \(F(6)=4\cdot 5=20\),
\(R(6)=1\cdot 5=5\) (because \(4\nmid 6\) yet \(\gcd(4,6)=2\)), and
\(G(6,2)=1\cdot 3\cdot 5=15\), recovering the odd double-factorial
solution \(5!!+1=4^2\). Moreover, for every prime \(p\) one has \(F(p)=R(p)=(p-1)!\), so the
Brocard--Ramanujan classification immediately singles out \(p=5\) as the
unique prime solution of both Kihel--Luca equations; all remaining
difficulty lies at composite parameters.

\begin{table}[ht]
\centering
\caption{Small values of \(n!\), \(T(n)\), \(F(n)\), \(R(n)\), and \(G(n,2)\) (the column \(G(n,2)\) is shown for all \(n\) for illustration; Theorem~\ref{thm:gauss} requires \(d\mid n\), hence \(2\mid n\) when \(d=2\)).}
\label{tab:small}
\small
\begin{tabular}{@{}rrrrrrl@{}}
\toprule
\(n\) & \(n!\) & \(T(n)\) & \(F(n)\) & \(R(n)\) & \(G(n,2)\) & Solutions in the two families \\
\midrule
\(1\) & \(1\) & \(1\) & \(1\) & \(1\) & \(1\) & --- \\
\(2\) & \(2\) & \(2\) & \(1\) & \(1\) & \(1\) & --- \\
\(3\) & \(6\) & \(3\) & \(2\) & \(2\) & \(3\) & --- \\
\(4\) & \(24\) & \(8\) & \(3\) & \(3\) & \(3\) & \(n!\,(5^2)\), \(F,R,G(4,2)\,(2^2)\) \\
\(5\) & \(120\) & \(5\) & \(24\) & \(24\) & \(15\) & \(n!\,(11^2)\), \(F,R\,(5^2)\) \\
\(6\) & \(720\) & \(36\) & \(20\) & \(5\) & \(15\) & \(6!/Q\) for \(Q\in\{2,6,9\}\), \(G(6,2)\,(4^2)\) \\
\(7\) & \(5040\) & \(7\) & \(720\) & \(720\) & \(105\) & \(n!\,(71^2)\) \\
\(8\) & \(40320\) & \(64\) & \(630\) & \(105\) & \(105\) & \(8!/8=7!\,(71^2)\) \\
\bottomrule
\end{tabular}
\end{table}

Throughout, we write \(\mathbb N=\{0,1,\ldots\}\); the classifications
below list the nonnegative square roots \(y\in\mathbb N\), and all
integer solutions in \(y\) follow by sign change. Our two main results
give complete, unconditional classifications of both two-parameter
families.

\begin{theorem}[Factorial divisor quotients]\label{thm:divisors}
Let \(n,Q\) be positive integers, set \(T(n)=\prod_{d\mid n}d\), and
suppose \(Q\mid T(n)\). Then for all \(y\in\mathbb N\),
\[
  \frac{n!}{Q} + 1 = y^2
\]
holds if and only if \((n,Q,y)\) is one of the nine triples
\[
  (4,1,5),\ (4,8,2),\ (5,1,11),\ (5,5,5),\ (6,2,19),\ (6,6,11),\ (6,9,9),\ (7,1,71),\ (8,8,71).
\]
\end{theorem}

Note that the solution \((6,9,9)\) arises because \(9\mid T(6)=36\),
even though \(9\) is not the product of a subset of distinct divisors of
\(6\); likewise \((8,8,71)\) reflects the identity \(8!/8=7!\).

\begin{theorem}[Gauss factorials]\label{thm:gauss}
For all positive integers \(n\) and \(d\) with \(d\mid n\) and all
\(y\in\mathbb N\),
\[
  \prod_{\substack{1\le k\le n\\ \gcd(k,d)=1}} k + 1 = y^2
\]
holds if and only if \((n,d,y)\) is one of the seven triples
\[
  (4,1,5),\ (4,2,2),\ (4,4,2),\ (5,1,11),\ (5,5,5),\ (6,2,4),\ (7,1,71).
\]
\end{theorem}

Specializing Theorems~\ref{thm:divisors} and~\ref{thm:gauss} to
\(Q=1\), \(Q=T(n)\), \(d=1\), \(d=n\), and \(d=2\) yields four
classifications as immediate corollaries.

\begin{corollary}\label{cor:specializations}
For \(n\ge 1\) and \(y\in\mathbb N\):
\begin{enumerate}
\item \textup{(Brocard--Ramanujan)} \(n!+1=y^2\) if and only if
  \((n,y)\in\{(4,5),(5,11),(7,71)\}\).
\item \textup{(Kihel--Luca equation~(9))} \(F(n)+1=y^2\) if and only if
  \((n,y)\in\{(4,2),(5,5)\}\).
\item \textup{(Kihel--Luca equation~(10))} \(R(n)+1=y^2\) if and only if
  \((n,y)\in\{(4,2),(5,5)\}\).
\item \textup{(Odd double factorials)} For even \(n\ge 2\),
  \((n-1)!!+1=y^2\) if and only if \((n,y)\in\{(4,2),(6,4)\}\).
\end{enumerate}
\end{corollary}

\subsection*{Strategy}
In~\cite{tariolle2026}, a solution \(n!+1=m^2\) with \(m>0\) splits into
consecutive coprime integers \(X=(m-1)/2\) and \(Y=(m+1)/2\) satisfying
\(XY=n!/4\), and summing the degree-six cyclic spectral height
inequality~\cite{openai-spectral,openai-math} in both orientations at
parameter \(q=4\) yields \(n<10^6\). Extending this framework to
Theorems~\ref{thm:divisors} and~\ref{thm:gauss} confronts four
obstructions that do not arise for \(n!\) alone:

\begin{enumerate}
\item \emph{Vanishing \(3\)-adic multiplicity and sharper spectral
  weights.} The \(q=4\) specialization of~\cite{tariolle2026} requires
  \(v_3(XY)\ge 5\), which fails whenever \(3\mid d\) in \(G(n,d)\). We
  instead use the \(q=13/4\) weighted profile of
  Hotta~\cite[Lemma~4.1 and Proposition~4.2]{hotta2026}, which tolerates
  \(v_3=0\) at the fixed cost \(3\log 3\) and tracks multiplicities up
  to \(10\) through an explicit loss function \(E(m)\).
\item \emph{A Lean-formalized gap-\(2\) spectral inequality for odd
  double factorials.} When \(d=2\) and \(n=2m\), the product
  \(G(2m,2)=(2m-1)!!\) is \emph{odd}. Any solution \((2m-1)!!+1=y^2\)
  therefore forces \(y\) to be \emph{even} and splits as \(G(2m,2)=AB\)
  with odd coprime factors \(A=y-1\) and \(B=y+1\) satisfying \(B-A=2\)
  rather than~\(1\). Hotta's general-displacement estimate~\cite[Proposition~4.2]{hotta2026}
  already gives the required bound at gap~\(2\). Its direct
  formalization presents a local difficulty at \(p=2\), where
  \(y_0\pm x\) have product~\(2\) and are no longer units. The identity
  \(z=t+xy_0\) resolves this difficulty, giving a \(2\)-adic unit with
  derivative valuation at least~\(-2\) and a normalization cap
  of~\(1/3\).
\item \emph{Self-contained analytic cutoffs without external prime
  constants.} No external explicit prime-counting estimates are needed.
  For Theorem~\ref{thm:divisors}, elementary Chebyshev
  bounds~\cite{tchebichef1852} cut off \(n\ge 40{,}000\), and \(800\)
  kernel-checked bit-length inequalities for \(\lcm(1,\dots,i)\) descend
  to \(n<8000\). For Theorem~\ref{thm:gauss}, writing \(r=\rad(d)\), we
  apply balanced Chebyshev-type periodic integer weight
  profiles~\cite{tchebichef1852,diamond-erdos1980} on periods
  \(P=360{,}360\) (\(188\) weights) and \(P=2520\) (\(48\) weights),
  convolved against~\(\Lambda\) via exact factorial identities adapted
  from~\cite{cobos2026}; together with Kihel and Luca's congruence
  obstructions for odd composite radicals, these give
  \(n<2.5\times 10^8\) for \(r=2\) and \(n<350{,}000\) for odd
  \(r\ge 5\).
\item \emph{Farey-interval core compression and dyadic jump sieves.}
  Below \(n=8000\), Theorem~\ref{thm:divisors} covers
  \(259{,}727{,}825\) pairs \((n,Q)\), with \(n=4620\) and \(n=5460\)
  each contributing \(19{,}140{,}625\) divisors \(Q\). Writing
  \(U=T(n)/Q=rs^2\) with \(r\) squarefree, a single determinant-one
  Farey interval \(a/b<c/d\) with \(b+d>\lfloor\sqrt{T(n)}\rfloor\)
  excludes an entire squarefree core \(r\) for all \(s\) simultaneously,
  collapsing all \(19{,}140{,}625\) cases at \(n=4620\) to \(32\) exact
  integer checks; across all \(7{,}988\) non-exceptional indices,
  \(49{,}978\) core checks exclude \(259{,}727{,}755\) pairs, while the
  remaining \(70\) pairs are checked directly. For \(d=2\), periodicity
  modulo~\(4096\) reduces the \(1.25\times 10^8\) indices to
  \(13{,}183{,}594\) dyadic candidates, discharged by kernel-checked
  jump blocks.
\end{enumerate}

Section~\ref{sec:spectral} sets up the weighted spectral height
inequalities at gaps~\(1\) and~\(2\). Section~\ref{sec:divisors} proves
Theorem~\ref{thm:divisors}. Section~\ref{sec:gauss} proves
Theorem~\ref{thm:gauss} and Corollary~\ref{cor:specializations}.
Section~\ref{sec:formal} documents the Lean~4 statements, paper-to-Lean
correspondence, and verification evidence.

\section{Weighted spectral height bounds at gaps one and two}\label{sec:spectral}

Our analytic engine is the formalized hexagonal (\(n=3\)) degree-six
cyclic spectral height inequality in OpenAI's Lean
library~\cite{openai-spectral,openai-math}, summarized in the exact
form used here in~\cite[Proposition~2]{tariolle2026}. Briefly, given
coprime positive integers \(A,B\) with \(B-A=\delta\in\{1,2\}\), we fix
an orientation \((X,Y)\in\{(A,B),(-B,-A)\}\) (so \(Y-X=\delta\)),
choose square roots \(x,y_0\in\Qbar\) with \(x^2=X\) and \(y_0^2=Y\),
put \(\alpha=y_0+x\), \(\beta=y_0-x\), and \(z=\alpha/\beta\), and apply
the cyclic bound to the inverse-stable two-element set
\(\{z,z^{-1}\}\) at spectral parameter \(q=13/4\). Recall
from~\cite[Section~2]{tariolle2026} that at each prime \(p\),
\(\mathrm{JBound}_p(u;c,d)\) means \(v_p(u)\ge c\) and \(v_p(Du)\ge d\)
for every approximate derivation \(D:\Qpbar\to\Cp\) (and
\(\mathrm{JExact}_p(u;c,d)\) strengthens this to \(v_p(u)=c\)), while
\(\mu_p=\tfrac23\min\{v_p(\alpha),v_p(\beta)\}\) is the local
normalization padding. Both analytic cutoffs in this paper invoke the
cyclic spectral inequality directly and do \emph{not} assume Beal's
conjecture.

\subsection*{Weighted local profile at \texorpdfstring{\(q=13/4\)}{q = 13/4} and gap~\texorpdfstring{\(1\)}{1}}
Write \(r_+=q(3/4)^{1/4}\) and \(r_-=q(1/12)^{1/4}\) for the two
hexagonal flag orbits \(s\in\{+,-\}\). In a fixed orientation \((X,Y)\),
a prime \(p\mid AB\) dividing \(X\) enters the short-flag orbit
\(s=+\) (via \(z-1=2x/\beta\)), whereas a prime dividing \(Y\) enters
the long-flag orbit \(s=-\) (via \(z+1=2y_0/\beta\)); reversing
\((A,B)\leftrightarrow(-B,-A)\) swaps these two orbits, while primes
\(p\nmid 6AB\) receive zero gain. At \(p\ne 3\) with multiplicity
\(m=v_p(AB)\ge 1\), the active clause of the hexagonal local
condition~\cite[Section~2]{tariolle2026} admits any \(0\le d\le c\le m/2\)
with \(d\le m/2-1\) and awards the local score
\[
  S_s(c,d) = \frac{2}{q-1}\bigl(\sqrt{r_s\,d(2c-d)}-c\bigr).
\]
Following Hotta~\cite[Lemma~4.1 and Proposition~4.2]{hotta2026}, we fix
\(q=13/4\) and rational lower approximations \(\rho_+=3.02446579<r_+\)
and \(\rho_-=1.74617613<r_-\) (verified by fourth powers). Setting
\(G_\pm(0)=0\), for \(m=1\) and \(m=2\) the light clause gives \(-1/2\)
and \(0\), respectively; for \(3\le m\le 10\), setting \(d=m/2-1\) and
\(c=\min\{m/2,(1+\rho_s)d/2\}\) produces the rational lower bounds
\(G_+(m),G_-(m)\) in Table~\ref{tab:weights}. For \(m>10\), shifting
both coordinates at \(m=10\) by \(h=(m-10)/2\) and applying the
elementary inequality \(\sqrt{(u+h)(v+h)}\ge \sqrt{uv}+h\) (\(u,v,h\ge 0\),
with \(u=d\), \(v=2c-d\)) gives continuation slopes at least
\(0.328488\) and \(0.142857\), whose average exceeds \(0.23567\). Define
the loss function \(E:\mathbb N\to\mathbb R\) by \(E(0)=0\), the values
in Table~\ref{tab:weights} for \(1\le m\le 10\), and \(E(m)=0.138\) for
\(m>10\). Note that \(E\) is nonincreasing on \(m\ge 1\).

\begin{table}[ht]
\centering
\caption{Rational gain bounds \(G_+,G_-\) and loss profile \(E(m)\) at \(q=13/4\) (from Hotta~\cite[Lemma~4.1]{hotta2026}).}
\label{tab:weights}
\footnotesize
\setlength{\tabcolsep}{4.5pt}
\begin{tabular}{@{}r*{10}{r}@{}}
\toprule
\(m\) & \(1\) & \(2\) & \(3\) & \(4\) & \(5\) & \(6\) & \(7\) & \(8\) & \(9\) & \(10\) \\
\midrule
\(10^6 G_+\) & \(-500000\) & \(0\) & \(449881\) & \(899740\) & \(1319801\) & \(1705702\) & \(2073880\) & \(2431557\) & \(2782459\) & \(3128720\) \\
\(10^6 G_-\) & \(-500000\) & \(0\) & \(165816\) & \(331633\) & \(497450\) & \(663267\) & \(829084\) & \(993666\) & \(1153554\) & \(1309916\) \\
\(10^3 E\)   & \(736\) & \(472\) & \(400\) & \(328\) & \(270\) & \(230\) & \(199\) & \(173\) & \(154\) & \(138\) \\
\bottomrule
\end{tabular}
\end{table}

At every prime \(p\ne 3\), Table~\ref{tab:weights} satisfies
\(\tfrac12(G_+(m)+G_-(m))\ge 0.23567\,m - E(m)\). At \(p=3\), the
inactive clause with unit jet \(\mathrm{JExact}_3(z;0,-1)\) gives
\(-3/2\) when \(m<5\), while the active clause with \(c=d=(m-5)/2\)
gives slopes \(0.328488\) and \(0.142857\) on \(m-5\) when \(m\ge 5\);
in both ranges, the average gain is at least \(0.23567\,m - E(m) - 3\),
requiring \emph{no} lower bound on \(v_3\). For any positive integer
\(M\), define the total weighted prime loss
\[
  W_E(M) = \sum_{p\mid M} E\bigl(v_p(M)\bigr)\log p.
\]
Using the archimedean bound
\(\log(|\alpha|^{2/3}+|\beta|^{2/3})\le \log 2 + \tfrac13\log\max\{A,B\}\)
with global archimedean allocation \(\log 2 + L_\infty\)
(\(L_\infty=\tfrac13\log\max\{A,B\}+10\)) and, in the notation
of~\cite[Section~2]{tariolle2026},
\(\log 2+\tfrac12\log 3+\max\{0,\log 3+\mathrm{budget}(13/4)\}<4\),
averaging the two orientations \((A,B)\) and \((-B,-A)\) gives the
weighted gap-\(1\) bound formalized in \code{KihelSpectral.lean}
(compare~\cite[Proposition~4.2]{hotta2026} at displacement~\(1\)).

\begin{proposition}[Weighted gap-\(1\) spectral bound]\label{prop:gap1}
Let \(A,B\) be coprime positive integers with \(B=A+1\).
Then
\begin{equation}\label{eq:gap1-raw}
  0.23567\,(\log A+\log B)
  \le \tfrac13\log B + 14 + W_E(AB) + 3\log 3.
\end{equation}
In particular, for \(M=4AB\),
\begin{equation}\label{eq:gap1}
  0.069\log M < W_E(AB) + 21.
\end{equation}
\end{proposition}

Indeed, \(B\le 2A\) yields \(B^2\le 2AB\), so
\(\tfrac13\log B \le \tfrac16(\log A+\log B+\log 2)\). Since
\(0.23567-\tfrac16 > 0.069\) and
\(14+3\log 3+\tfrac16\log 2+0.069\log 4 < 21\),~\eqref{eq:gap1-raw}
immediately implies~\eqref{eq:gap1}.

\subsection*{Gap-\texorpdfstring{\(2\)}{2} local analysis and Lean formalization}
For odd double factorials, the factors \(A=y-1\) and \(B=y+1\) are odd
and satisfy \(B-A=2\). The final inequality~\eqref{eq:gap2} below also
follows from Hotta~\cite[Proposition~4.2]{hotta2026} by specializing
the displacement to~\(2\) (since \(20+\tfrac23\log 2<21\)). Here we give
a direct Lean formalization (\code{GaussGapTwo.lean} and
\code{GaussSpectral.lean}) using an integral expression for \(z\) and an
explicit \(2\)-adic normalization cap of~\(1/3\).

\begin{proposition}[Weighted gap-\(2\) spectral bound]\label{prop:gap2}
Let \(A,B\) be odd coprime positive integers with \(B=A+2\). Then
\begin{equation}\label{eq:gap2-raw}
  0.23567\,(\log A+\log B)
  \le \tfrac13\log B + 14 + W_E(AB) + 3\log 3 + 2\log 2.
\end{equation}
In particular, for \(G=AB\),
\begin{equation}\label{eq:gap2}
  0.069\log G < W_E(G) + 21.
\end{equation}
\end{proposition}

\begin{proof}
Fix signed integers \((X,Y)\in\{(A,B),(-B,-A)\}\), so \(Y-X=2\), and
choose \(x,y_0\in\Qbar\) with \(x^2=X\) and \(y_0^2=Y\). Put
\(\alpha=y_0+x\), \(\beta=y_0-x\), and \(z=\alpha/\beta\). Then
\(\alpha\beta = y_0^2-x^2 = Y-X = 2\), and
\(z-1=2x/\beta\), \(z+1=2y_0/\beta\). Because \(X\) and \(Y\) have the
same sign, the archimedean estimate
\(\log(|\alpha|^{2/3}+|\beta|^{2/3})\le \log 2 + \tfrac13\log B\) holds
exactly as at gap~\(1\).

At every odd prime \(p\), the integer \(2\) is a \(p\)-adic unit,
so \(\alpha\beta=2\) forces \(v_p(\alpha)=v_p(\beta)=0\). The
normalization padding vanishes (\(\mu_p=0\)) and the marked jets
\(z\mp 1 = 2x/\beta,\ 2y_0/\beta\) satisfy the same local bounds as in
Proposition~\ref{prop:gap1}.

At \(p=2\), both \(A\) and \(B\) are odd, so \(v_2(X)=v_2(Y)=0\), and
the coarse square-root jet bound (\code{coarseRoot} in
\code{LowJets.lean}) gives \(\mathrm{JBound}_2(x;0,-2)\) and
\(\mathrm{JBound}_2(y_0;0,-2)\), hence
\(\mathrm{JBound}_2(xy_0;0,-2)\). Put \(t=(X+Y)/2=Y-1\in\mathbb Z\).
Multiplying numerator and denominator by \(y_0+x\) and using
\(y_0^2-x^2=2\), we obtain the integral expressions
\[
  z = \frac{(y_0+x)^2}{y_0^2-x^2} = \frac{X+Y+2xy_0}{2} = t + xy_0,
  \qquad
  z^{-1} = t - xy_0.
\]
Thus both \(z\) and \(z^{-1}\) satisfy \(\mathrm{JBound}_2(\cdot;0,-2)\).
Since \(z\cdot z^{-1}=1\), we have \(v_2(z)=0\), yielding
\(\mathrm{JExact}_2(z;0,-2)\). The inactive local clause at \(p=2\)
(where \(\mathrm{vd}(2)=\mathrm{wild}(2)=0\)) therefore admits the
score \(-2\). Meanwhile, \(v_2(\alpha),v_2(\beta)\ge 0\) and
\(v_2(\alpha)+v_2(\beta)=v_2(2)=1\), so
\[
  \mu_2 = \tfrac23\min\{v_2(\alpha),v_2(\beta)\} \le \tfrac13.
\]
Hence taking \(\mathrm{cap}(2)=1/3\) (and \(\mathrm{cap}(p)=0\) for
\(p\ne 2\)) satisfies the global threshold
\(9+\tfrac13\log 2 \le 10 \le \tfrac13\log B+10\) (within the global
archimedean allocation \(\log 2 + \tfrac13\log B + 10\)), while
subtracting \(2\log 2\) from the left-hand side of each orientation.
Averaging the two orientations gives~\eqref{eq:gap2-raw}.

Finally, \(B=A+2\le 3A\) implies \(B^2\le 3AB\), so
\(\tfrac13\log B \le \tfrac16(\log G+\log 3)\). Because
\(0.23567-\tfrac16 > 0.069\) and
\(14+3\log 3+2\log 2+\tfrac16\log 3 < 21\), we obtain~\eqref{eq:gap2}.
\end{proof}

\section{Factorial divisor quotients}\label{sec:divisors}

We now prove Theorem~\ref{thm:divisors}. Throughout this section,
\(n\ge 1\), \(T(n)=\prod_{d\mid n}d\), \(F(n)=n!/T(n)\) is the product
of nondivisors of \(n\) in \([1,n]\), and \(Q\) is a positive divisor
of \(T(n)\).

\subsection*{Analytic cutoff \texorpdfstring{\(n<8000\)}{n < 8000}}
Pairing each divisor \(d\mid n\) with \(n/d\) gives
\(T(n)^2=n^{\tau(n)}\), where \(\tau(n)\le 2\sqrt{n}\) (each divisor
pair has one member \(\le\sqrt{n}\)). Since \(Q\mid T(n)\), we obtain
\(\log Q\le \log T(n)\le \sqrt{n}\log n\), and hence by the elementary
bound \(\log(n!)\ge n(\log n-1)\),
\begin{equation}\label{eq:div-log-lower}
  \log(n!/Q) \ge n(\log n - 1) - \sqrt{n}\log n.
\end{equation}
For every \(n\ge 10\), the even integer \(d_0=2(\lfloor n/2\rfloor -1)\)
satisfies \(n/2 < d_0 < n\), so \(d_0\nmid n\) and therefore
\(2\mid d_0\mid F(n)\mid n!/Q\). Any solution \(n!/Q+1=y^2\) with
\(n\ge 10\) thus forces \(y\) to be odd and \(n!/Q = 4X(X+1)\) with
\(X=(y-1)/2>0\).

\begin{lemma}\label{lem:div-mass}
Suppose \(n\ge 10\), \(Q\mid T(n)\), and \(n!/Q=4X(X+1)\) with \(X>0\).
Let \(\Delta_2,\dots,\Delta_{10}\) be the successive drops of the loss
profile \(E\), namely
\[
  1000\,(\Delta_2,\dots,\Delta_{10}) = (264,72,72,58,40,31,26,19,16),
\]
and set
\[
  \mathcal G(n) = 0.736\,\psi(n) - \sum_{j=2}^{10}\Delta_j\,\psi(n/j),
\]
where \(\psi(x)=\sum_{k\le x}\Lambda(k)\) is the second Chebyshev
function. Then
\begin{equation}\label{eq:div-mass}
  W_E\bigl(X(X+1)\bigr) \le \mathcal G(n) + 0.736\log(2n).
\end{equation}
\end{lemma}

\begin{proof}
Every prime \(p\mid Q\) divides \(T(n)\) and therefore divides \(n\).
Hence for every prime \(p\nmid 2n\), the identity
\(n!=4Q\cdot X(X+1)\) gives
\(v_p(X(X+1))=v_p(n!)\ge \lfloor n/p\rfloor\). By monotonicity of
\(E\) on positive integers and the telescoping identity
\(E(k) = 0.736 - \sum_{j=2}^{10}\Delta_j\,\ind_{k\ge j}\) for \(k\ge 1\),
every prime \(p\le n\) with \(p\nmid 2n\) satisfies
\[
  E\bigl(v_p(X(X+1))\bigr)
  \le \Phi_n(p) := 0.736 - \sum_{j=2}^{10}\Delta_j\,\ind_{jp\le n},
\]
while primes \(p>n\) do not divide \(n!\). For the finitely many bad
primes \(p\mid 2n\), we bound \(E(v_p(X(X+1)))\le 0.736\), which adds at
most \(0.736\sum_{p\mid 2n}\log p \le 0.736\log(2n)\) independently of
the exponents of \(Q\). Because
\(\sum_{j=2}^{10}\Delta_j = 0.598 < 0.736\), we have \(\Phi_n(m)\ge 0\)
for every integer \(m\ge 1\); we may therefore replace \(\sum_{p\le n}\)
by \(\sum_{m\le n}\Phi_n(m)\Lambda(m)\), which evaluates directly to
\(\mathcal G(n)\).
\end{proof}

\begin{lemma}\label{lem:div-cutoff}
If \(n,Q\ge 1\) satisfy \(Q\mid T(n)\) and \(n!/Q+1=y^2\) for some
\(y\in\mathbb N\), then \(n<8000\).
\end{lemma}

\begin{proof}
Suppose \(n\ge 8000\). Combining Proposition~\ref{prop:gap1}
(\eqref{eq:gap1}), the lower bound~\eqref{eq:div-log-lower}, and
Lemma~\ref{lem:div-mass} yields \(L(n)\,n < \mathcal G(n)\), where
\[
  L(x) = 0.069\left(\log x - 1 - \frac{\log x}{\sqrt{x}}\right)
         - \frac{0.736\log(2x)+21}{x}.
\]
The elementary Chebyshev inequalities~\cite{tchebichef1852} formalized in
\code{KihelDivisorsCheby.lean} use
\(C(x)=\ell(x)-\ell(x/2)-\ell(x/3)-\ell(x/5)+\ell(x/30)\) with
\(\ell(x)=\log(\lfloor x\rfloor!)\), which satisfies
\(\psi(x)-\psi(x/6)\le C(x)\le\psi(x)\); this yields \(\psi(x)>0.90x\)
for \(x\ge 4000\) and (after four iterations at step \(x/6\))
\(\psi(x)<1.12x\) for \(x\ge 40{,}000\). For \(n\ge 40{,}000\), this
gives \(\mathcal G(n) < 0.64103\,n\), whereas \(L(n) > 0.6512\)
(verified in \code{KihelLcmEndpoint.lean}), a contradiction. Thus
\(n<40{,}000\).

For \(8000\le n<40{,}000\), we have \(L(n) > 0.5406\). Partition the
interval into \(800\) blocks \([a,a+40)\) with \(a=8000+40k\)
(\(0\le k<800\)), and put \(b_i=\lfloor\log_2\lcm(1,\dots,i)\rfloor\).
Since \(\psi(i)=\log\lcm(1,\dots,i)\) and \(0.6931<\log 2<0.6932\),
monotonicity of \(\psi\) implies \(\mathcal G(n) < 0.540\,a \le 0.540\,n\)
whenever the integer inequality
\[
  736\cdot 6932\,(b_{a+40}+1)
  < 5{,}400{,}000\,a + 6931\sum_{j=2}^{10}(1000\Delta_j)\,b_{\lfloor a/j\rfloor}
\]
holds. All \(800\) inequalities are checked in the Lean kernel in
\code{KihelLcmDispatch.lean}, contradicting \(0.5406\,n < L(n)\,n < \mathcal G(n)\).
Hence \(n<8000\).
\end{proof}

\subsection*{Exact Farey-interval certificates for \texorpdfstring{\(1\le n<8000\)}{1 <= n < 8000}}
As \(n\) ranges over \(1\le n<8000\), there are \(259{,}727{,}825\)
admissible pairs \((n,Q)\) with \(Q\mid T(n)\). At \(n=4620 =
2^2\cdot 3\cdot 5\cdot 7\cdot 11\), for instance, \(\tau(4620)=48\) and
\(T(4620)=2^{48}\cdot 3^{24}\cdot 5^{24}\cdot 7^{24}\cdot 11^{24}\) has
\(49\cdot 25^4 = 19{,}140{,}625\) divisors \(Q\) (and \(n=5460\) has the
same count). Testing each \(Q\) individually would be expensive; instead,
we factor out squares from the complementary divisor \(U=T(n)/Q\) and
exclude an entire squarefree core at once by a single Farey interval.
Geometrically, a solution of \(Ds^2+1=y^2\) with \(1\le s\le S\) would
place the rational \(y/s\) in \((\sqrt{D},\sqrt{D+1}]\). If this
interval lies strictly between two Farey neighbors \(a/b<c/d\) with
\(b+d>S\), no such rational can exist.

\begin{lemma}[Farey-interval core exclusion]\label{lem:farey}
Let \(D,S\in\mathbb N\) with \(S\ge 1\). Suppose positive integers
\(a,b,c,d\) satisfy
\begin{equation}\label{eq:farey-cond}
  cb - ad = 1, \qquad b+d > S, \qquad a^2 \le D b^2, \qquad (D+1)d^2 < c^2.
\end{equation}
Then \(D s^2 + 1 \ne y^2\) for every integer \(1\le s\le S\) and every
\(y\in\mathbb N\).
\end{lemma}

\begin{proof}
Suppose \(D s^2 + 1 = y^2\) with \(1\le s\le S\). Then
\[
  (as)^2 = a^2 s^2 \le D b^2 s^2 < (D s^2 + 1) b^2 = (yb)^2,
\]
so \(as < yb\), i.e., \(as+1\le yb\). Likewise \(y^2 = Ds^2+1 \le (D+1)s^2\)
gives
\[
  (yd)^2 \le (D+1)d^2 s^2 < c^2 s^2,
\]
so \(yd+1\le cs\). Multiplying the first inequality by \(d\) and the
second by \(b\) and adding yields
\[
  (as)d + (yd)b + (b+d) \le (yb)d + (cs)b.
\]
Using \(cb = ad+1\), the right-hand side equals \((as)d + (yd)b + s\),
whence \(b+d\le s\le S\), contradicting \(b+d>S\).
\end{proof}

To apply Lemma~\ref{lem:farey} at a fixed index \(n\), write
\(T(n)=\prod_{i=1}^t p_i^{e_i}\) and \(S=\lfloor\sqrt{T(n)}\rfloor\).
For any \(Q\mid T(n)\), the complementary divisor \(U=T(n)/Q\) factors
as \(U=r s^2\) where \(r\) is one of the \(2^t\) squarefree products of
a subset of \(\{p_1,\dots,p_t\}\) and \(1\le s\le S\) (since
\(s^2\le U\le T(n)\)). Then \(n!/Q = F(n)U = (F(n)r)s^2\), so one Farey
witness~\eqref{eq:farey-cond} for \(D=F(n)r\) simultaneously rules out
\emph{every} \(Q\mid T(n)\) sharing the squarefree core \(r\). At
\(n=4620\) (and \(n=5460\)), all \(19{,}140{,}625\) divisors \(Q\)
collapse to just \(2^5=32\) Farey witnesses.

As a concrete illustration, consider \(n=14\), where \(T(14)=196\),
\(S=14\), \(F(14)=14!/196=444{,}787{,}200\), and the four squarefree
cores are \(r\in\{1,2,7,14\}\). For \(r=2\), we have
\(D=889{,}574{,}400\) and \(\lfloor\sqrt{D}\rfloor=29{,}825\). The Farey
neighbors
\[
  \frac{a}{b} = 29{,}825 + \frac{8}{11} = \frac{328{,}083}{11},
  \qquad
  \frac{c}{d} = 29{,}825 + \frac{3}{4} = \frac{119{,}303}{4}
\]
satisfy \(119{,}303\cdot 11 - 328{,}083\cdot 4 = 1\), \(b+d=15>14=S\),
\(328{,}083^2 = 107{,}638{,}454{,}889 \le 107{,}638{,}502{,}400 = D\cdot 11^2\),
and
\((D+1)\cdot 4^2 = 14{,}233{,}190{,}416 < 14{,}233{,}205{,}809 = 119{,}303^2\),
simultaneously excluding both \(Q=98\) (\(s=1\)) and \(Q=2\) (\(s=7\)).
The Lean kernel verifies~\eqref{eq:farey-cond} using only exact
natural-number arithmetic.

\begin{proof}[Proof of Theorem~\ref{thm:divisors}]
By Lemma~\ref{lem:div-cutoff}, it remains to consider \(1\le n<8000\).
Besides the small indices \(1\le n\le 8\), three indices require direct
checks, namely \(9,10,12\). At each of these, some core admits a
rational of denominator at most \(S\) whose square lies in \((D,D+1)\).
For instance, at \(n=9,r=3\) we have \(D=40{,}320\), \(S=5\), and
\((1004/5)^2=40{,}320+\tfrac{16}{25}\). The other exceptional cores are
\((10,2),(12,2),(12,3)\). Exact square checks on the \(70\)
corresponding pairs \((n,Q)\) (\code{KihelFareySmall.lean}) yield
precisely the nine triples of Theorem~\ref{thm:divisors}. For the
remaining \(7{,}988\) indices \(n\in[11,7999]\setminus\{12\}\)
(\(259{,}727{,}755\) pairs), \(800\) kernel-checked batch modules verify
the prime factorization of \(T(n)\) and \(49{,}978\) Farey
witnesses~\eqref{eq:farey-cond} covering every squarefree core \(r\) of
\(T(n)\) (\code{KihelFarey.exclude}), ruling out all solutions.
Conversely, direct arithmetic checks all nine listed triples.
\end{proof}

\section{Gauss factorials and odd double factorials}\label{sec:gauss}

We now prove Theorem~\ref{thm:gauss} and
Corollary~\ref{cor:specializations}. Throughout, \(n,d\ge 1\) with
\(d\mid n\), and \(r=\rad(d)=\prod_{p\mid d}p\).

\subsection*{Radical reduction and congruence obstructions}
Since \(\gcd(k,d)=1\) depends only on the prime divisors of \(d\), we
have \(G(n,d)=G(n,r)\) with \(r\mid n\) squarefree. Partitioning
\(\{1,\dots,n\}\) into \(n/r\) consecutive blocks of length \(r\) shows
that \(G(n,r)\) is a product of \((n/r)\varphi(r)\) distinct positive
integers, whence
\begin{equation}\label{eq:gauss-fact-lower}
  G(n,r) \ge \bigl((n/r)\varphi(r)\bigr)!.
\end{equation}
The same block decomposition rules out all even composite radicals and
restricts the prime factors of odd composite radicals.

\begin{lemma}[Congruence obstructions]\label{lem:gauss-cong}
Suppose \(r\ge 1\) is squarefree, \(r\mid n\), and \(G(n,r)+1=y^2\).
\begin{enumerate}
\item If \(r\) is even, then \(r=2\).
\item If \(r>1\) is odd and either \(r\) is composite or \(n/r\) is
  even, then every prime \(p\mid r\) satisfies \(p\equiv \pm 1\pmod 8\).
\end{enumerate}
\end{lemma}

\begin{proof}
(1) Suppose \(r\) is even and \(r>2\), and write \(r=2s\) with \(s>1\)
odd, so \(r\equiv 2\pmod 4\) and \(\varphi(r)\) is even. Pairing \(k\)
with \(r-k\) on the first block (which has no fixed point
\(k=r/2=s\), since \(\gcd(s,2s)=s>1\)) gives
\(\prod_{1\le k\le r,\,\gcd(k,r)=1} k \equiv 1\pmod 4\) (since
\(k(r-k)\equiv 2k-k^2\equiv 1\pmod 4\) for every odd \(k\)). Shifting a
block by \(a r\) multiplies each odd factor by \((-1)^a\pmod 4\);
because the number of factors \(\varphi(r)\) is even, every block has
product \(\equiv 1\pmod 4\). Thus \(G(n,r)+1\equiv 2\pmod 4\),
contradicting \(y^2\in\{0,1\}\pmod 4\).

(2) Suppose \(r>1\) is odd and composite, and let \(p\mid r\) be prime.
By the Chinese remainder theorem, the product of the units modulo \(r\)
reduces modulo \(p\) to \(((p-1)!)^{\varphi(r/p)}\equiv (-1)^{\varphi(r/p)}\equiv 1\pmod p\)
by Wilson's theorem, since \(r/p>1\) is odd and \(\varphi(r/p)\) is
even. Hence every block of length \(r\) has product \(\equiv 1\pmod p\),
so \(G(n,r)\equiv 1\pmod p\). The same conclusion holds when \(r=p\) is
prime and \(n/p\) is even, since \((-1)^{n/p}=1\). Therefore
\(y^2 = G(n,r)+1 \equiv 2\pmod p\), forcing \(\bigl(\frac{2}{p}\bigr)=1\)
and hence \(p\equiv\pm 1\pmod 8\).
\end{proof}

Lemma~\ref{lem:gauss-cong} generalizes
\cite[Theorem~6]{kihel-luca2008} from \(G(n,n)\) to \(G(n,r)\). By
Lemma~\ref{lem:gauss-cong}, every solution falls into one of three
branches: \(r=1\) (where \(G(n,1)=n!\), imported directly from the
pinned Brocard--Ramanujan proof~\cite{tariolle2026}), \(r=2\) (odd
double factorials), or odd squarefree \(r\ge 3\).

\subsection*{Self-contained Chebyshev-type periodic factorial profiles}
Estimating the terms \(\psi(n/j)\) separately, as in
Lemma~\ref{lem:div-cutoff}, gives too large a coefficient of \(n\) for
the Gauss-factorial branches. Instead, we majorize the entire loss
profile by a periodic linear combination of floor functions. The key is
to balance the coefficients so that the \(N\log N\) terms cancel after
convolution with the von Mangoldt
function~\cite{tchebichef1852,diamond-erdos1980}.

The two profiles are formalized in \code{GaussProfile.lean} and
\code{GaussOddProfile.lean}, using factorial-sum identities and packed
checks adapted from~\cite{cobos2026} in \code{GaussFactorialSums.lean}
and \code{GaussPackedCheck.lean}.

Fix a period \(P\), integers \(N\ge P\) and \(1\le J\le P\), and integer
weights \(a_d\) supported on divisors \(d\mid P\) satisfying the balance
condition \(\sum_{d\mid P} a_d/d = 0\). Define the \(P\)-periodic step
function
\[
  E_L(j) = \sum_{d\mid P} a_d\lfloor j/d\rfloor.
\]
Let \(\nu:\mathbb N\to\mathbb N\) satisfy \(\nu(j)\ge 10\) for
\(j\ge J\). In our applications, \(\nu\) is chosen so that
\(E(\nu(\lfloor N/p\rfloor))\) bounds the loss at each prime \(p\le N\)
from above; primes absent from the product contribute zero, since
\(E(0)=0\). Suppose \(E_L(j)\ge 0\) for all \(j\ge 0\),
\(E_L(j)\ge 138{,}000\) for all \(1\le j<P\), and
\(E_L(j)\ge 10^6 E(\nu(j))\) for all \(1\le j<J\). Since \(E(m)=0.138\)
for \(m\ge 10\), we obtain
\[
  10^6 E(\nu(j)) \le E_L(j) + 138{,}000\,\ind_{j\ge P}
\]
for every \(j\ge 1\), with nonnegative right-hand side. Summing over
prime powers \(q\le N\) weighted by \(\Lambda(q)\) and applying both
the exact identity
\(\sum_{q\le N}\Lambda(q)\lfloor N/(dq)\rfloor = \log(\lfloor N/d\rfloor!)\)
and the elementary bound
\(\bigl|\log(\lfloor N/d\rfloor!)-\bigl(\tfrac{N}{d}\log\tfrac{N}{d}-\tfrac{N}{d}\bigr)\bigr|\le \log N+1\)
for \(1\le d\le N\) (\code{GaussFactorialSums.lean}) gives
\begin{equation}\label{eq:periodic-profile}
\begin{aligned}
  10^6 \sum_{p\le N} E\bigl(\nu(\lfloor N/p\rfloor)\bigr)\log p
  &\le \sum_{d\mid P} a_d \log(\lfloor N/d\rfloor!)
       + 138{,}000\,\psi(N/P) \\
  &\le \Bigl(-\sum_{d\mid P}\frac{a_d\log d}{d}\Bigr) N
       + \Bigl(\sum_{d\mid P}|a_d|\Bigr)(\log N+1) \\
  &\qquad + 138{,}000\,\psi(N/P),
\end{aligned}
\end{equation}
where the leading \(N\log N\) term cancels by the balance condition
\(\sum a_d/d=0\), and the tail \(\psi(N/P)\) is bounded by the
elementary estimate \(\psi(x)\le (\log 4+4)x < 5.4\,x\). Every finite
check on \(0\le j<P\) is discharged inside the Lean kernel via binary
packed checking (\code{GaussPackedCheck.lean}). We instantiate this
schema twice: with \((P,\nu(j),J)=(360{,}360,\lceil j/2\rceil,19)\) for
\(r=2\), and \((P,\nu(j),J)=(2520,j-\lfloor j/5\rfloor,12)\) for odd
\(r\ne 3\).

\subsection*{The odd double-factorial branch (\texorpdfstring{\(r=2\)}{r = 2})}
For \(m\in\mathbb N\), define \(P_m=\prod_{0\le i<m}(2i+1)\) (so
\(P_0=1\) and \(P_m=G(2m,2)=(2m-1)!!\) for \(m\ge 1\)). Every odd prime
\(p\le 2m\) divides \(P_m\) at least \(\lceil\lfloor 2m/p\rfloor/2\rceil\)
times (counting odd multiples of \(p\) up to \(2m\)).

\begin{lemma}\label{lem:double-cutoff}
If \(m,y\in\mathbb N\) satisfy \(P_m+1=y^2\), then
\(n=2m < 2.5\times 10^8\).
\end{lemma}

\begin{proof}
Assume \(n=2m\ge 2.5\times 10^8\). Since \(P_m=(2m-1)!!\) is odd, \(y\)
is even and \(A=y-1\), \(B=y+1\) are odd coprime positive integers with
\(B=A+2\) and \(AB=P_m\), so Proposition~\ref{prop:gap2} yields
\(0.069\log P_m < W_E(P_m) + 21\).

In \code{GaussProfile.lean}, we instantiate~\eqref{eq:periodic-profile}
with \(P=360{,}360 = 2^3\cdot 3^2\cdot 5\cdot 7\cdot 11\cdot 13\),
\(J=19\), \(\nu(j)=\lceil j/2\rceil = \lfloor(j+1)/2\rfloor\), and
\(188\) integer weights \(a_d\). Kernel evaluation confirms the balance
condition, \(E_L(j)\ge 138{,}000\) on \(1\le j<P\), the required
pointwise lower bounds on \(1\le j<19\), the main slope bound
\(-\sum (a_d\log d)/d \le 631{,}880\), and
\(\sum |a_d| \le 526\times 10^6\). For \(n\ge 2.5\times 10^8\), we have
\(\log n + 1 \le 21\,n/(2.5\times 10^8)\) (so the error term contributes
at most \(44.2\,n\)) and \(138{,}000\cdot 5.4/360{,}360 < 2.1\),
giving a scaled slope below \(631{,}880 + 44.2 + 2.1 < 632{,}000\) and
hence \(W_E(P_m) < 0.632\,n\).

On the other hand, comparing even and odd factors term by term gives
\((2m)!/P_m^2 = \prod_{i=1}^m \frac{2i}{2i-1} \le \prod_{i=1}^m\frac{2i+1}{2i-1} = 2m+1\),
so \(2\log P_m \ge \log((2m)!)-\log(2m+1) \ge n(\log n-1)-\log(n+1)\).
Using \(\log(2.5\times 10^8)>19.3369\), this yields
\(0.069\log P_m > 0.6326\,n - 1\) for \(n\ge 2.5\times 10^8\),
contradicting \(W_E + 21 < 0.632\,n + 21\).
\end{proof}

To check the remaining \(1.25\times 10^8\) indices \(0\le m<1.25\times 10^8\),
we exploit a \(2\)-adic filter (\code{GaussDoubleSieve.lean}). Because
the product of the \(2048\) odd residues modulo~\(4096\) is
\(\equiv 1\pmod{4096}\) and the factors repeat modulo~\(4096\), the
sequence \(P_m\bmod 4096\) is periodic in \(m\) with period \(2048\),
and only \(216\) of the \(2048\) residue classes (\(\approx 10.55\%\))
make \(P_m+1\) a square modulo~\(4096\). Across
\(0\le m<1.25\times 10^8\), this filter leaves exactly
\(13{,}183{,}594\) candidate rows: the two solutions \(m\in\{2,3\}\)
(\(n\in\{4,6\}\)) and \(13{,}183{,}592\) excluded indices. The
certificate generator searches the \(32\) smallest primes
\(q\equiv 3\pmod 4\) exceeding \(2.5\times 10^8\); for each excluded
candidate, a witness prime \(q\) and \(0<a<q\) certify
\(P_m+1+a^2\equiv 0\pmod q\) (if \(P_m+1=y^2\), then
\((y/a)^2\equiv -1\pmod q\), impossible because \(q\equiv 3\pmod 4\)).
Only the first \(25\) of these primes occur as witnesses, so the Lean
checker maintains a shared residue modulo their product, advancing
directly from one accepted dyadic slot to the next across \(30{,}518\)
blocks grouped into \(477\) kernel-checked shards
(\code{GaussDoubleAssembled.lean}), leaving only \(n\in\{4,6\}\).

\subsection*{The odd radical branch (\texorpdfstring{\(r\ge 3\)}{r >= 3})}
Now suppose \(r\ge 3\) is odd and squarefree, \(r\mid n\), and
\(G(n,r)+1=y^2\). For \(n\ge 32\), the factors
\(2\cdot 4\cdot 8\cdot 16\cdot 32 = 2^{15}\) are all coprime to \(r\)
and therefore divide \(G(n,r)\). Hence \(y\) is odd, and setting
\(A=(y-1)/2\) gives \(G(n,r)=4A(A+1)\) with \(v_2(A(A+1))\ge 13\),
while no prime dividing \(r\) divides \(A(A+1)\).

\begin{lemma}\label{lem:odd-cutoff}
If \(r\ge 3\) is odd and squarefree, \(r\mid n\), and \(G(n,r)+1=y^2\),
then one of the following holds:
\begin{enumerate}
\item \(r=3\) and \(n < 6\times 10^6\);
\item \(r=5\) and \(n < 150{,}000\);
\item \(r\ge 7\) is prime and \(n < 80{,}000\);
\item \(r\) is composite (with every prime \(p\mid r\) satisfying
  \(p\equiv\pm 1\pmod 8\)) and \(n < 350{,}000\).
\end{enumerate}
\end{lemma}

\begin{proof}
For \(r=3\), the first ten positive integers coprime to~\(3\) are
\(1,2,4,5,7,8,10,11,13,14\), so the argument of Lemma~\ref{lem:div-mass}
applies with thresholds \(k_2,\dots,k_{10}\) given by
\(2,4,5,7,8,10,11,13,14\) in place of \(2,\dots,10\)
(\code{KihelMass.lean}). Using the sharper Chebyshev
bounds \(\psi(x)<1.108x\) for \(x\ge 10^6\) and \(\psi(x)>0.92x\) for
\(x\ge 70{,}000\) (\code{KihelCheby.lean}), we obtain
\(0.736(1.108)-0.92\sum_{j=2}^{10}\Delta_j/k_j < 0.6446\), whence
Proposition~\ref{prop:gap1} gives
\(0.069\log G(n,3) < 0.6446\,n + 21\) for \(n\ge 10^6\). On the other
hand,~\eqref{eq:gauss-fact-lower} with \(\varphi(3)/3=2/3\) gives
\(G(n,3)\ge (2n/3)!\), so for \(n\ge 6\times 10^6\) we get
\(0.069\log G(n,3) > 0.645\,n\), a contradiction (\code{odd_bound}).

Now assume \(r\ne 3\) and \(n\ge 80{,}000\). By
Lemma~\ref{lem:gauss-cong}(2), if \(r\) is composite then every prime
\(p\mid r\) satisfies \(p\equiv\pm 1\pmod 8\), so the smallest prime
dividing \(r\) is at least \(7\) (and the next admissible prime after
\(7\) is \(17>14\)); if \(r\) is prime then \(r\ge 5\). In
either case, there is an integer \(b\ge 5\) (\(b=r\) when \(r\) is
prime, \(b=7\) when \(r\) is composite) such that every \(1\le k\le 14\)
with \(b\nmid k\) is coprime to \(r\). Consequently, for every prime
\(p\nmid 2r\) with \(j=\min(\lfloor n/p\rfloor,12)\), at least
\(\nu(j)=j-\lfloor j/5\rfloor\) multiples of \(p\) appear in \(G(n,r)\),
so \(E(v_p(A(A+1)))\le E(\nu(j))\); primes dividing \(r\) contribute
nothing to \(W_E(A(A+1))\), while \(p=2\) satisfies
\(v_2(A(A+1))\ge 13\) (covered by \(E(13)=0.138\)). Instantiating the
periodic convolution~\eqref{eq:periodic-profile} at \(P=2520\),
\(J=12\), with \(48\) integer weights verifying the required pointwise
lower bounds on \(1\le j<12\) (\code{GaussOddProfile.lean}, slope
\(\le 580{,}507\), \(\sum |a_d|\le 38{,}786{,}500\)) gives
\(W_E(A(A+1)) < 0.588\,n\) for \(n\ge 80{,}000\), whence
Proposition~\ref{prop:gap1} yields
\[
  0.069\log G(n,r) < 0.588\,n + 21.
\]
Comparing against~\eqref{eq:gauss-fact-lower} produces
\(0.069\log G(n,r) > 0.589\,n\) in each complementary range
(\code{odd_tight_bound}): for prime \(r\ge 7\) (\(\varphi(r)/r\ge 6/7\))
from \(n\ge 80{,}000\); for \(r=5\) (\(\varphi(5)/5=4/5\)) from
\(n\ge 150{,}000\); and for composite admissible \(r\) from
\(n\ge 350{,}000\). In the composite case, every prime \(p\mid r\)
satisfies \(p\equiv\pm 1\pmod 8\), so when \(\omega(r)\le 4\) we have
\(\varphi(r)/r \ge \tfrac{6}{7}\cdot\tfrac{16}{17}\cdot\tfrac{22}{23}\cdot\tfrac{30}{31} > 0.7467\),
while when \(\omega(r)\ge 5\), writing \(\rho(r)=\varphi(r)/r\) and
\(Q_r=\prod_{p\mid r}(p-1)\le\varphi(r)\), the totient estimate of
\code{KihelTotient.lean} gives
\(\rho(r)(\log Q_r - 1) > 0.72\cdot 13 = 9.36\), whence
\(0.069\cdot 9.36 = 0.64584 > 0.589\).
\end{proof}

For the finite check remaining after Lemma~\ref{lem:odd-cutoff}, the certificate
generator searches the \(32\) smallest primes \(q\equiv 3\pmod 4\)
exceeding \(6\times 10^6\); only the first \(23\) occur as witnesses, so
the Lean checker works modulo their product. For \(r=3\), \(G(3m,3)\) obeys the recurrence
\(G(3(k+1),3) = G(3k,3)(3k+1)(3k+2)\), and two contiguous
kernel-checked chains generated during replay---\(41\) early shards on
\([1,333{,}334)\) (\fpath{GaussOddGenerated/EarlyAll.lean}) and \(204\)
subsequent shards on \([333{,}334,2\times 10^6)\)
(\fpath{GaussOddGenerated/ThreeAll.lean}), \(245\) shards in total---rule
out every \(1\le m<2\times 10^6\). Of the \(5{,}217{,}435\) initial
odd-radical pairs \((n,r)\) below \(10^6\), \(4{,}884{,}102\) have
\(r\ne 3\); filtering by the bounds of Lemma~\ref{lem:odd-cutoff} and
the congruence conditions of Lemma~\ref{lem:gauss-cong}(2) retains
\(188{,}386\) pairs across \(342\) generated shards
(\fpath{GaussOddKernelGenerated/KeptAll.lean}), comprising \(188{,}385\)
modular obstructions and the exceptional pair \((5,5)\). For each
excluded pair, the inclusion-exclusion factorization
\[
  G(n,r) = \prod_{t\mid r}\bigl(t^{n/t}(n/t)!\bigr)^{\mu(t)} = \frac{N}{D}
\]
is checked modulo a witness prime \(q\equiv 3\pmod 4\) with
\(D\not\equiv 0\), \(a\not\equiv 0\), and
\(N + D(1+a^2)\equiv 0\pmod q\); since \(D\not\equiv 0\pmod q\),
dividing by \(D\) gives \(G(n,r)+1\equiv -a^2\pmod q\), so
\(G(n,r)+1=y^2\) would force \((y/a)^2\equiv -1\pmod q\), impossible
for \(q\equiv 3\pmod 4\). Only \((n,r)=(5,5)\) survives.

\begin{proof}[Proof of Theorem~\ref{thm:gauss} and Corollary~\ref{cor:specializations}]
Suppose \(G(n,d)+1=y^2\) with \(d\mid n\), and put \(r=\rad(d)\). If
\(r=1\), then \(d=1\) and the pinned Brocard--Ramanujan theorem
gives \((n,d,y)\in\{(4,1,5),(5,1,11),(7,1,71)\}\). If \(r\) is even,
Lemma~\ref{lem:gauss-cong}(1) forces \(r=2\); Lemma~\ref{lem:double-cutoff}
and the \(r=2\) finite cover force \(n\in\{4,6\}\), lifting back to
\((n,d,y)\in\{(4,2,2),(4,4,2),(6,2,4)\}\) (since \(d\mid n\) with
\(\rad(d)=2\) allows \(d\in\{2,4\}\) at \(n=4\) and only \(d=2\) at
\(n=6\)). If \(r\ge 3\) is odd, Lemma~\ref{lem:odd-cutoff} and the odd
finite covers force \((n,r)=(5,5)\), hence \((n,d,y)=(5,5,5)\). Direct
evaluation confirms all seven triples, establishing
Theorem~\ref{thm:gauss}.

Finally, Corollary~\ref{cor:specializations} follows directly: setting
\(Q=1\) in Theorem~\ref{thm:divisors} (or \(d=1\) in
Theorem~\ref{thm:gauss}) yields~(1); setting \(Q=T(n)\) in
Theorem~\ref{thm:divisors} uses \(n!/T(n)=F(n)\) and eliminates the
seven triples where \(Q\ne T(n)\), yielding~(2); setting \(d=n\) in
Theorem~\ref{thm:gauss} yields~(3); and setting \(d=2\) for even
\(n\ge 2\) uses \(G(n,2)=(n-1)!!\), yielding~(4).
\end{proof}

\section{Formalization and verification}\label{sec:formal}

\subsection*{Formal statements}
Both main classifications and the three Gauss corollaries are archived
in~\cite{tariolle-zenodo-v2} and integrated in the
repository~\cite{tariolle-kihel-repo} under
\fpath{generalizations/divisors/} and \fpath{generalizations/gauss/}.
The Lean statement corresponding to Theorem~\ref{thm:divisors} is proved
in \code{KihelFareyLiteral.lean} (checked independently in
\code{CheckKihelFareyLiteral.lean}):
\begin{quote}\footnotesize\microtypesetup{expansion=false}
\begin{verbatim}
theorem KihelDivisors.classification (n Q y : ℕ) (hn : 0 < n) (hQ : 0 < Q)
    (hd : Q ∣ ∏ d ∈ n.divisors, d) :
    n.factorial / Q + 1 = y ^ 2 ↔
      (n = 4 ∧ Q = 1 ∧ y = 5) ∨ (n = 4 ∧ Q = 8 ∧ y = 2) ∨
      (n = 5 ∧ Q = 1 ∧ y = 11) ∨ (n = 5 ∧ Q = 5 ∧ y = 5) ∨
      (n = 6 ∧ Q = 2 ∧ y = 19) ∨ (n = 6 ∧ Q = 6 ∧ y = 11) ∨
      (n = 6 ∧ Q = 9 ∧ y = 9) ∨ (n = 7 ∧ Q = 1 ∧ y = 71) ∨
      (n = 8 ∧ Q = 8 ∧ y = 71)
\end{verbatim}
\end{quote}
Since \(Q\mid T(n)\mid n!\), natural-number division
\code{n.factorial / Q} is exact. The repository~\cite{tariolle-kihel-repo}
also provides \code{KihelDivisors.brocard} (\(Q=1\)) and
\code{KihelDivisors.kihel_luca_9} (\(Q=T(n)\)), proved via reduction
lemmas in \code{KihelDivisorsCorollariesCore.lean} and instantiated in
\code{KihelDivisorsCorollaries.lean}.

The Lean statement corresponding to Theorem~\ref{thm:gauss} and its
three corollaries are proved in \code{KihelGauss.lean} (checked
independently in \code{CheckKihelGauss.lean}):
\begin{quote}\footnotesize\microtypesetup{expansion=false}
\begin{verbatim}
theorem KihelGauss.classification (n d y : ℕ) (hn : 0 < n) (hd : 0 < d)
    (hdn : d ∣ n) :
    (∏ k ∈ Finset.Icc 1 n with k.Coprime d, k) + 1 = y ^ 2 ↔
      (n = 4 ∧ d = 1 ∧ y = 5) ∨ (n = 4 ∧ d = 2 ∧ y = 2) ∨
      (n = 4 ∧ d = 4 ∧ y = 2) ∨ (n = 5 ∧ d = 1 ∧ y = 11) ∨
      (n = 5 ∧ d = 5 ∧ y = 5) ∨ (n = 6 ∧ d = 2 ∧ y = 4) ∨
      (n = 7 ∧ d = 1 ∧ y = 71)
theorem KihelGauss.brocard (n y : ℕ) (hn : 0 < n) :
    n ! + 1 = y ^ 2 ↔ (n = 4 ∧ y = 5) ∨ (n = 5 ∧ y = 11) ∨ (n = 7 ∧ y = 71)
theorem KihelGauss.kihel_luca_10 (n y : ℕ) (hn : 0 < n) :
    (∏ k ∈ Finset.Icc 1 n with k.Coprime n, k) + 1 = y ^ 2 ↔
      (n = 4 ∧ y = 2) ∨ (n = 5 ∧ y = 5)
theorem KihelGauss.odd_double_factorial (n y : ℕ) (hn : 0 < n) (he : Even n) :
    (n - 1)‼ + 1 = y ^ 2 ↔ (n = 4 ∧ y = 2) ∨ (n = 6 ∧ y = 4)
\end{verbatim}
\end{quote}
Every statement uses only standard Lean~4 and Mathlib primitives
(\code{Nat.factorial}, \code{Nat.divisors}, \code{Finset.Icc},
\code{Nat.Coprime}, and \code{Nat.doubleFactorial}), so auditing the
statements requires trusting no custom definitions.

\subsection*{Paper-to-Lean correspondence}
Tables~\ref{tab:blueprint-div} and~\ref{tab:blueprint-gauss} map each
main step of the paper to its Lean~4 declaration and axiom footprint,
where \(\mathcal A\) denotes Lean's three standard axioms
\code{propext}, \code{Classical.choice}, and \code{Quot.sound}, and
\(\mathcal A'\) denotes the subset \code{propext}, \code{Quot.sound}.
The Axioms column gives exact \texttt{\#print axioms} footprints for
every logged declaration (including both main classifications, all five
corollaries/reductions, and the \(\mathcal A'\) kernel steps); entries
marked \(\subseteq\mathcal A\) in Table~\ref{tab:blueprint-gauss} are
intermediate declarations whose dependencies are bounded above by
\(\mathcal A\) via the logged final theorems. The
repository~\cite{tariolle-kihel-repo} also preserves the earlier
standalone formalizations of equations~(9) and~(10) in
\fpath{equation-9/} and \fpath{equation-10/}~\cite{tariolle-zenodo-eq910}.

\begin{table}[ht]
\centering
\caption{Paper-to-Lean correspondence for Theorem~\ref{thm:divisors} (\code{generalizations/divisors/}).}
\label{tab:blueprint-div}
\scriptsize
\setlength{\tabcolsep}{4pt}
\begin{tabular}{@{}llll@{}}
\toprule
Paper result & Module & Declaration & Axioms \\
\midrule
Proposition~\ref{prop:gap1} (general) & \code{KihelSpectral.lean} & \code{Kihel.pair_bound} & \(\mathcal A\) \\
Proposition~\ref{prop:gap1} (quotients) & \code{KihelDivisorsSpectral.lean} & \code{spectral_quotient_upper} & \(\mathcal A\) \\
Log lower bound~\eqref{eq:div-log-lower} & \code{KihelDivisorsLog.lean} & \code{quotient_log_lower} & \(\mathcal A\) \\
Lemma~\ref{lem:div-mass} & \code{KihelDivisorsMass.lean} & \code{upper_mass} & \(\mathcal A\) \\
Chebyshev bounds & \code{KihelDivisorsCheby.lean} & \code{psi_lower_4000}, \code{psi_upper_40000} & \(\mathcal A\) \\
\(800\) \(\lcm\) rows & \code{KihelLcmDispatch.lean} & \code{all_rows} & \(\mathcal A'\) \\
Lemma~\ref{lem:div-cutoff} & \code{KihelLcmDispatch.lean} & \code{bound_8000} & \(\mathcal A\) \\
Lemma~\ref{lem:farey} & \code{KihelFareyKernel.lean} & \code{KihelFarey.Gap.sound} & \(\mathcal A'\) \\
Core cover soundness & \code{KihelFareyExact.lean} & \code{KihelFarey.exclude} & \(\mathcal A\) \\
Small \(n\) (\(n\le 10\) or \(n=12\)) & \code{KihelFareySmall.lean} & \code{finite_small}, \code{exclude_9/10/12} & \(\mathcal A\) \\
Theorem~\ref{thm:divisors} & \code{KihelFareyLiteral.lean} & \code{KihelDivisors.classification} & \(\mathcal A\) \\
Corollary~\ref{cor:specializations}(1) & \code{KihelDivisorsCorollariesCore.lean} & \code{brocard_of_classification} & \(\mathcal A\) \\
Corollary~\ref{cor:specializations}(2) & \code{KihelDivisorsCorollariesCore.lean} & \code{kihel_luca_9_of_classification} & \(\mathcal A\) \\
\bottomrule
\end{tabular}
\end{table}

\begin{table}[ht]
\centering
\caption{Paper-to-Lean correspondence for Theorem~\ref{thm:gauss} (\code{generalizations/gauss/}).}
\label{tab:blueprint-gauss}
\scriptsize
\setlength{\tabcolsep}{4pt}
\begin{tabular}{@{}llll@{}}
\toprule
Paper result & Module & Declaration & Axioms \\
\midrule
Gap-\(2\) local analysis & \code{GaussGapTwo.lean} & \code{GapTwo.oriented_local} & \(\subseteq\mathcal A\) \\
Proposition~\ref{prop:gap2} & \code{GaussSpectral.lean} & \code{GapTwo.pair_bound} & \(\mathcal A\) \\
Lemma~\ref{lem:gauss-cong}(1) & \code{GaussEven.lean} & \code{even_rad_composite_impossible} & \(\subseteq\mathcal A\) \\
Lemma~\ref{lem:gauss-cong}(2) (composite) & \code{GaussCore.lean} & \code{odd_admissible} & \(\subseteq\mathcal A\) \\
Lemma~\ref{lem:gauss-cong}(2) (prime) & \code{GaussOddKept.lean} & \code{prime_even_admissible} (private) & \(\subseteq\mathcal A\) \\
Period-\(360{,}360\) profile & \code{GaussProfile.lean} & \code{Profile.upper} & \(\mathcal A\) \\
Lemma~\ref{lem:double-cutoff} & \code{GaussDoubleLarge.lean} & \code{double_bound} & \(\mathcal A\) \\
Period-\(2520\) profile & \code{GaussOddProfile.lean} & \code{OddProfile.upper} & \(\subseteq\mathcal A\) \\
Lemma~\ref{lem:odd-cutoff} (\(r=3\)) & \code{GaussOddLarge.lean} & \code{odd_bound} & \(\subseteq\mathcal A\) \\
Lemma~\ref{lem:odd-cutoff} (\(r\ne 3\)) & \code{GaussOddTight.lean} & \code{odd_tight_bound} & \(\mathcal A\) \\
\(r=2\) cover (\(477\) shards) & \code{GaussDoubleAssembled.lean} & \code{GaussDoubleAssembled.allBlocks} & \(\mathcal A\) \\
Reduced cover assembly & \code{GaussReducedAssembly.lean} & \code{finiteInputs_of_reduced_covers} & \(\mathcal A\) \\
Odd \(r\) classification & \code{GaussOddSolved.lean} & \code{odd_divisor_classification} & \(\mathcal A\) \\
Theorem~\ref{thm:gauss} & \code{KihelGauss.lean} & \code{KihelGauss.classification} & \(\mathcal A\) \\
Corollary~\ref{cor:specializations}(1,3) & \code{KihelGauss.lean} & \code{brocard}, \code{kihel_luca_10} & \(\mathcal A\) \\
Corollary~\ref{cor:specializations}(4) & \code{KihelGauss.lean} & \code{odd_double_factorial} & \(\mathcal A\) \\
\bottomrule
\end{tabular}
\end{table}

\subsection*{Trusted computing base and checks}
Both main classifications and the three Gauss corollaries report
exactly \(\mathcal A\) under \texttt{\#print axioms} (some intermediate
kernel theorems use strictly fewer axioms), with no \code{sorry}, no
\code{native_decide}, and no extra number-theoretic hypothesis. Using
\code{decide +kernel} avoids trusting Lean's compiler pipeline (unlike
\code{native_decide}) and keeps all Python and C++ certificate
generators outside the trusted computing base, while still relying on
Lean's kernel and its GMP-backed natural-number arithmetic.

All proofs were checked in Lean~\code{4.36.0}
(\code{611c117bfaf7})~\cite{demoura-ullrich} against pinned
\code{mathlib4} (\code{fc4f59e577fe})~\cite{mathlib-paper} and the
pinned Brocard--Ramanujan snapshot
\code{064826230832}~\cite{tariolle-brocard-repo} (carrying the pinned
\code{openai/math} spectral sources at revision
\code{d8a83e95f278}~\cite{openai-math}); the Gauss factorial-sum and
packed-check utilities adapt~\cite{cobos2026} (commit
\code{3bb563d2a1dc}, Apache-2.0). The Zenodo~2.0.0 archive~\cite{tariolle-zenodo-v2} records kernel checks
for every component of both classifications and the three Gauss
corollaries. Separate import files verify the literal types of both
classifications and report the types and axioms of the three
corollaries. In addition, \code{leanchecker} replayed the proof bodies
of the final \(77\) double-factorial shards (lots~\(400\)--\(476\)) with
the same Lean~\code{4.36.0} kernel. The repository~\cite{tariolle-kihel-repo} also includes the two
separately verified divisor-specialization lemmas and their
instantiations, together with certificate generators, component-wise
replay scripts, dependency pins, and SHA-256 manifests.

\section*{Contributions}

Florent Tariolle initiated and directed the project. In his previous
work~\cite{tariolle2026}, he noticed a similarity between Brocard's
equation and the one studied in the Beal preprint~\cite{beal}; this
observation ultimately led to the resolution of the Brocard--Ramanujan
problem, a century and a half after Brocard first posed it. He then
wondered whether an AI model could itself recognize similar
opportunities for extending the method. At his request, GPT-6.3 Astra
identified equations~(9) and~(10) of Kihel and
Luca~\cite{kihel-luca2008}, and subsequently proposed the two broader
families of factorial divisor quotients and Gauss factorials studied
here. GPT-6.3 Astra agents developed the arguments for both
classifications and formalized the complete proofs in Lean.

Both proofs rely on the formalized spectral height
inequality~\cite{openai-spectral,openai-math} and build on
Tariolle~\cite{tariolle2026} and Hotta's weighted estimates for coprime
pairs at arbitrary displacement~\cite{hotta2026}. The divisor-quotient
proof combines a self-contained Chebyshev and least-common-multiple
cutoff~\cite{tchebichef1852} with exact Farey-interval certificates
covering all squarefree divisor cores simultaneously. The
Gauss-factorial proof formalizes the gap-\(2\) specialization in Lean,
applies Chebyshev-type periodic factorial
profiles~\cite{tchebichef1852,diamond-erdos1980,cobos2026}, and combines
them with the congruence restrictions originating in Kihel and Luca's
work~\cite{kihel-luca2008}, discharging the remaining finite cases
inside the Lean kernel.

\begingroup
\sloppy
\bibliographystyle{unsrt}
\bibliography{brocard-generalizations}

\begin{thebibliography}{10}

\bibitem{brocard1876}
Henri Brocard.
\newblock Question 166.
\newblock {\em Nouvelle Correspondance Math{\'e}matique}, 2:287, 1876.

\bibitem{brocard1885}
Henri Brocard.
\newblock Question 1532.
\newblock {\em Nouvelles Annales de Math{\'e}matiques (3)}, 4:391, 1885.

\bibitem{ramanujan1913}
Srinivasa Ramanujan.
\newblock Question 469.
\newblock {\em Journal of the Indian Mathematical Society}, 5:59, 1913.

\bibitem{tariolle2026}
Florent Tariolle.
\newblock A {Lean} proof of the {Brocard--Ramanujan} conjecture.
\newblock Preprint,
  \href{https://arxiv.org/abs/2612.26449}{\texttt{arXiv:2612.26449}}, 2026.

\bibitem{kihel-luca2008}
Omar Kihel and Florian Luca.
\newblock Variants of the {Brocard--Ramanujan} equation.
\newblock {\em Journal de Th{\'e}orie des Nombres de Bordeaux}, 20(2):353--363,
  2008.
\newblock \href{https://doi.org/10.5802/jtnb.631}{doi:10.5802/jtnb.631}.

\bibitem{kihel-luca-togbe2010}
Omar Kihel, Florian Luca, and Alain Togb{\'e}.
\newblock Variants of the {Diophantine} equation $n!+1=y^2$.
\newblock {\em Portugaliae Mathematica}, 67(1):1--11, 2010.
\newblock \href{https://doi.org/10.4171/PM/1855}{doi:10.4171/PM/1855}.

\bibitem{cosgrave-dilcher2011}
John~B. Cosgrave and Karl Dilcher.
\newblock An introduction to {Gauss} factorials.
\newblock {\em The American Mathematical Monthly}, 118(9):812--829, 2011.
\newblock
  \href{https://doi.org/10.4169/amer.math.monthly.118.09.812}{doi:10.4169/amer.math.monthly.118.09.812}.

\bibitem{ulas2012}
Maciej Ulas.
\newblock Some observations on the {Diophantine} equation $y^2=x!+{A}$ and
  related results.
\newblock {\em Bulletin of the Australian Mathematical Society},
  86(3):377--388, 2012.
\newblock
  \href{https://doi.org/10.1017/S0004972712000512}{doi:10.1017/S0004972712000512}.

\bibitem{gao2026}
Mingze Gao.
\newblock An unconditional solution of the even double factorial
  {Brocard--Ramanujan} equation in {Lean} 4.
\newblock Preprint, Zenodo, 2026.
\newblock
  \href{https://doi.org/10.5281/zenodo.25408835}{doi:10.5281/zenodo.25408835}.

\bibitem{openai-spectral}
{OpenAI}.
\newblock Absolute spectral height inequalities on the projective line.
\newblock OpenAI Math Release preprint, \texttt{openai/math}, revision
  \texttt{d8a83e95f278}, 14 December 2026.
\newblock \url{https://github.com/openai/math}.

\bibitem{openai-math}
{OpenAI}.
\newblock {OpenAI} {Math} {Lean} formalization library.
\newblock GitHub repository \texttt{openai/math},
  \href{https://github.com/openai/math/tree/d8a83e95f2784780115951f4e26343f0de305676/lean}{\texttt{lean/}}
  directory, revision \texttt{d8a83e95f278}, 2026.
\newblock \url{https://github.com/openai/math}.

\bibitem{hotta2026}
Kika Zen-U Hotta.
\newblock The {Brocard--Ramanujan} equation and the separation of factorials
  from perfect powers.
\newblock Preprint, \href{https://hexagonmath.org/2612.02559v1}{Hexagon
  2612.02559v1}, 2026.

\bibitem{tchebichef1852}
Pafnuty~Lvovich Tchebichef.
\newblock M{\'e}moire sur les nombres premiers.
\newblock {\em Journal de Math{\'e}matiques Pures et Appliqu{\'e}es (1)},
  17:366--390, 1852.

\bibitem{diamond-erdos1980}
Harold~G. Diamond and Paul Erd{\H{o}}s.
\newblock On sharp elementary prime number estimates.
\newblock {\em L'Enseignement Math{\'e}matique (2)}, 26:313--321, 1980.

\bibitem{cobos2026}
Javier Cobos~del {\'A}lamo and {The lean-matveev-theorem contributors}.
\newblock {Matveev's} theorem in {Lean} 4: a formalization of {Matveev's} lower
  bound for linear forms in logarithms.
\newblock Software, GitHub repository \texttt{jcobosmeta/lean-matveev-theorem},
  commit \texttt{3bb563d2a1dc}, Apache-2.0, 2026.
\newblock \url{https://github.com/jcobosmeta/lean-matveev-theorem}.

\bibitem{tariolle-zenodo-v2}
Florent Tariolle.
\newblock {Lean} 4 formalizations of factorial divisor-quotient and {Gauss}
  factorial equations ($n!/{Q}+1=y^2$ and ${G}(n,d)+1=y^2$).
\newblock Software archive, version 2.0.0, Zenodo, 2026.
\newblock
  \href{https://doi.org/10.5281/zenodo.25448144}{doi:10.5281/zenodo.25448144}.

\bibitem{tariolle-kihel-repo}
Florent Tariolle.
\newblock Factorial divisor quotients, {Gauss} factorials, and equations
  (9)--(10) of {Kihel} and {Luca}.
\newblock GitHub repository \texttt{Tariolle/kihel-luca}, 2026.
\newblock \url{https://github.com/Tariolle/kihel-luca}.

\bibitem{tariolle-zenodo-eq910}
Florent Tariolle.
\newblock {Lean} proofs for {Kihel} and {Luca}'s variants (9) and (10) of the
  {Brocard--Ramanujan} equation.
\newblock Software archive, version \texttt{git-dd28bd9}, Zenodo, 2026.
\newblock
  \href{https://doi.org/10.5281/zenodo.25425632}{doi:10.5281/zenodo.25425632}.

\bibitem{demoura-ullrich}
Leonardo de~Moura and Sebastian Ullrich.
\newblock The {Lean} 4 theorem prover and programming language.
\newblock In {\em Automated Deduction -- CADE 28}, volume 12699 of {\em Lecture
  Notes in Computer Science}, pages 625--635. Springer, 2021.
\newblock
  \href{https://doi.org/10.1007/978-3-030-79876-5_37}{doi:10.1007/978-3-030-79876-5\_37}.

\bibitem{mathlib-paper}
{The mathlib Community}.
\newblock The {Lean} mathematical library.
\newblock In {\em Proceedings of the 9th ACM SIGPLAN International Conference
  on Certified Programs and Proofs (CPP 2020)}, pages 367--381. ACM, 2020.
\newblock
  \href{https://doi.org/10.1145/3372885.3373824}{doi:10.1145/3372885.3373824}.

\bibitem{tariolle-brocard-repo}
Florent Tariolle.
\newblock {Brocard--Ramanujan} $\cdot$ {Erd\H{o}s} \#398: {Lean} 4
  formalization and modular certificate.
\newblock GitHub repository \texttt{Tariolle/brocard-ramanujan}, pinned
  snapshot \texttt{064826230832}, 2026.
\newblock
  \url{https://github.com/Tariolle/brocard-ramanujan/tree/064826230832ae3fdbad50cc0b242df1a528839b}.

\bibitem{beal}
{OpenAI}.
\newblock {Beal's} conjecture and primes of order three.
\newblock OpenAI Math Release preprint, \texttt{openai/math}, revision
  \texttt{d8a83e95f278}, 14 December 2026.
\newblock \url{https://github.com/openai/math}.

\end{thebibliography}
\endgroup
\end{document}